\documentclass[pdflatex,sn-mathphys-num]{sn-jnl}

\usepackage{graphicx}%
\usepackage{amsmath,amssymb,amsfonts}%
\usepackage{amsthm}%
\usepackage{mathtools}%
\usepackage{xcolor}%
\usepackage{booktabs}%

\theoremstyle{thmstyleone}%
\newtheorem{theorem}{Theorem}[section]%
\newtheorem{corollary}[theorem]{Corollary}%
\newtheorem{lemma}[theorem]{Lemma}%
\newtheorem{proposition}[theorem]{Proposition}%
\newtheorem*{mainA}{Theorem A}%
\newtheorem*{mainB}{Theorem B}%
\newtheorem*{mainC}{Theorem C}%
\newtheorem*{mainD}{Theorem D}%

\theoremstyle{thmstyletwo}%
\newtheorem{remark}[theorem]{Remark}%

\theoremstyle{thmstylethree}%
\newtheorem{definition}[theorem]{Definition}%

\numberwithin{equation}{section}

\newcommand{\Dr}{{}^{C}\mathcal{D}^{\,p(\cdot)}}
\newcommand{\I}[2]{\mathcal{I}^{\,#1}_{#2^+}}
\newcommand{\Pp}{\mathcal{P}}

\begin{document}

\title[Memory reset in piecewise constant-order Caputo equations]{Memory reset in piecewise constant-order Caputo equations: refinement limits, exact propagators and exponential decay}

\author*[1]{\fnm{Thwiba A.} \sur{Khalid}}\email{tabdulrhman@bu.edu.sa}

\affil*[1]{\orgdiv{Department of Mathematics, Faculty of Science}, \orgname{Al-Baha University}, \orgaddress{\city{Al-Baha}, \postcode{65526}, \country{Saudi Arabia}}}

\abstract{For Caputo equations whose order is constant on the pieces of a partition, the
pieces may be joined by restarting the memory at each node while the state is
transmitted. We show that this reset convention has precise analytical
consequences. Under refinement the reset problem has no limit; after a
partition-dependent normalisation of the forcing it converges at first order to
the memoryless equation $y'=f(t,y)$, whatever the orders, whereas holding the
lower limit at the origin gives a first-order limit with memory. The solution
operator is a chain: a Gronwall inequality whose bound is a product of per-piece
Mittag-Leffler factors gives Ulam--Hyers stability on every partition without a
smallness condition, and for linear equations this product is the exact
propagator, which yields the Lyapunov exponents of periodic switching schedules.
On the half-line the product converges if and only if an explicit series of
Lipschitz constants and dwell times converges; we prove an exponential-type
stability estimate that approximate solutions attain up to a constant factor,
so that Ulam--Hyers stability fails for every linear equation with non-negative
coefficient. In the dissipative regime, up to the linearisation threshold, the
reset turns the algebraic decay of Mittag-Leffler functions into exponential
decay at the rate of the linearised equation, and Ulam--Hyers stability holds on
the half-line with a sharp constant independent of the partition and of the
orders.}



\maketitle

\section{Introduction}\label{sec:intro}

Variable-order fractional operators, introduced by Samko and
Ross~\cite{SamkoRoss1993,Samko1995} and developed
in~\cite{LorenzoHartley2002,Ortigueira2019,Garrappa2021}, describe hereditary
systems whose memory changes in time. Their central analytical difficulty is the
failure of the semigroup property, which removes the passage from a
differential to an integral equation; the answer to even basic questions then
depends on which variable-order operator is adopted, as quadratic Lyapunov
estimates already show~\cite{KhalidTaha2026Lyapunov}. The standard remedy is to
freeze the order on the pieces of a partition, so that classical fractional
calculus applies on each piece~\cite{UmarovSteinberg2009,Zhang2018RACSAM,TelliSouidStamova2023,Hristova2024Tempered}.

Once the order is frozen, the pieces must be joined, and the literature does
this in inequivalent ways: the blocks may be decoupled~\cite{TelliSouidStamova2023},
each approximating problem may carry one order on the whole interval with the
lower limit at the origin~\cite{Telli2026InfinitePartition}, or the memory may be
\emph{reset} at the nodes $t_k$ while the state is transmitted continuously
across them, as in the diffusion models with changing modes of Umarov and
Steinberg~\cite{UmarovSteinberg2009}. We study the reset convention
(Definition~\ref{def:vcd}) for the scalar problem
\begin{equation}\label{eq:ivp}
\Dr u(t)=f\bigl(t,u(t)\bigr),\qquad u(0)=u_0 ,
\end{equation}
where $p(\cdot)\equiv p_k$ on the $k$-th piece $J_k=(t_{k-1},t_k]$, of length
$\Delta_k$. On each piece \eqref{eq:ivp} is a constant-order Caputo problem with
lower terminal $t_{k-1}$, so the solution operator is a \emph{chain}: a
perturbation present at $t_{k-1}$ enters the next piece as an initial value and
is amplified there by a factor which, for a Lipschitz constant $\ell_k$ on
$J_k$, is at most
\begin{equation}\label{eq:kappa-intro}
\kappa_k=E_{p_k}\bigl(\ell_k\Delta_k^{\,p_k}\bigr),
\end{equation}
$E_p$ being the Mittag-Leffler function. The reset is usually adopted for
convenience. We show that it has precise consequences, of four kinds.

\begin{mainA}[Refinement]
For constant forcing and a uniform partition into $n$ pieces, the reset
solutions diverge at a rate between $n^{1-q_+}$ and $n^{1-q_-}$, whereas holding
the lower limit at the origin gives uniform convergence at first order
(Proposition~\ref{prop:formulations}). For Lipschitz $f$, the reset problem with
the forcing multiplied on $J_k$ by $\Gamma(p_k+1)\Delta_k^{\,1-p_k}$ converges at
first order in the mesh to the solution of $y'=f(t,y)$, $y(0)=u_0$, for every
choice of orders in $(0,1]$ (Theorem~\ref{thm:memoryless}); without the
normalisation it diverges under positive forcing (Corollary~\ref{cor:unscaled}).
\end{mainA}

Thus in the reset convention the partition is a datum of the model rather than
a discretisation parameter, and the quantitative approximation of a variable
order by piecewise constant ones, raised in~\cite{Telli2026InfinitePartition},
is a question about the junction convention rather than the operator. Rates
established under other conventions~\cite{Khalid2026psi} cannot be expected to
transfer to the reset setting.

\begin{mainB}[The product propagator]
If a continuous $w\ge0$ satisfies the reset Volterra inequality
\eqref{eq:pieceineq} with constant data $\sigma_0$, then $w\le\sigma_0\prod_k\kappa_k$, each factor being attained
(Lemma~\ref{lem:gronwall}). Consequently \eqref{eq:ivp} is Ulam--Hyers stable on
every finite partition, with constant $(1+\Phi)\prod_k\kappa_k$ and no smallness
condition (Theorem~\ref{thm:stab}). For $f(t,u)=au$ the product
$\prod_kE_{p_k}(a\Delta_k^{\,p_k})$ is the exact propagator, and a periodic
schedule has the Lyapunov exponent $\tau^{-1}\sum_{k=1}^m\ln E_{p_k}(a\Delta_k^{\,p_k})$
(Proposition~\ref{prop:exact}).
\end{mainB}

\begin{mainC}[Growth on the half-line]
For an infinite partition, $\prod_k\kappa_k<\infty$ if and only if
$\sum_k\ell_k\Delta_k^{\,p_k}<\infty$ (Theorem~\ref{thm:dichotomy}), which fails
for every schedule with $t_k\to\infty$ when $\inf_k\ell_k>0$. Under bounded data
and non-degenerate dwell times, every $\varepsilon$-approximate solution stays
within $\varepsilon(1+\Phi_{K(t)})\prod_{k\le K(t)}\kappa_k\le C\varepsilon(1+t)e^{\lambda^\sharp t}$
of the solution, and the factor $1+\Phi_{K(t)}$ can be replaced by a constant
when $\inf_k\ell_k>0$. For $f(t,u)=au$ with $a>0$ there are approximate
solutions that attain the product up to a constant factor, so the rate is
sharp, and for every $a\ge0$ Ulam--Hyers stability on $[0,\infty)$ fails
(Theorem~\ref{thm:halfline}).
\end{mainC}

\begin{mainD}[Decay]
For $\Dr u=-bu+g(t,u)$ with $b>0$ and $L=\mathrm{Lip}(g)<b$, solutions are
dominated by the linear reset equation with coefficient $-(b-L)$: with dwell
times bounded away from $0$ and $\infty$ they converge to each other
exponentially, at a rate that is attained, whereas for a single constant order
the decay is only algebraic. Ulam--Hyers stability holds on $[0,\infty)$ for
every schedule, with the sharp constant $\max\{1,1/(b-L)\}$
(Theorem~\ref{thm:dissipative}).
\end{mainD}

Theorems~C and~D are two sides of one mechanism: the reset makes the long-time
behaviour multiplicative in the per-piece factors, which amplify when the linear
part is non-negative and contract when it is dissipative.

\smallskip\noindent\emph{Related work.} For piecewise constant-order
reductions, existence, uniqueness and Ulam--Hyers stability have been obtained
by fixed-point arguments~\cite{Zhang2018RACSAM,TelliSouidStamova2023,Hristova2024Tempered,Telli2026InfinitePartition};
there the estimates involve independent bounds on the pieces rather than their
product. The passage from a Gronwall inequality to Ulam--Hyers--Mittag-Leffler
stability goes back to Wang and Li~\cite{WangLi2014}; exponential-type
Ulam--Hyers stability on the half-line was obtained by Gao, Yu and
Wang~\cite{GaoYuWang2015} under integrability of the Lipschitz function in
time, which Theorem~C does not require. Mittag-Leffler stability in the
Lyapunov sense goes back to~\cite{LiChenPodlubny2009}, and a randomly switched
variable-order system is treated by multiple Lyapunov functions
in~\cite{MuLiLong2026}. Frozen-order Mittag-Leffler functions and the algebraic
decay they produce in variable-order Caputo systems are studied
in~\cite{Khalid2026FOML}; Theorem~D shows that under the reset convention the
decay becomes exponential. For impulsive Caputo equations the choice of lower
limit at the impulse instants is known to change the solution
concept~\cite{Feckan2012Concept,AgarwalHristovaORegan2017}; Theorem~A shows that
for piecewise constant orders the analogous choice changes the refinement limit
itself.

\smallskip\noindent\emph{Organisation.} Section~\ref{sec:prelim} fixes the
operator and the problem. Sections~\ref{sec:refine}--\ref{sec:decay} prove
Theorems~A--D, and Section~\ref{sec:numerics} illustrates them numerically.

\section{Preliminaries}\label{sec:prelim}

\subsection{Operators}
For $\alpha>0$, $c\ge0$ and $w$ integrable on $[c,d]$ let
\[
\I{\alpha}{c}w(t)=\frac{1}{\Gamma(\alpha)}\int_c^t(t-s)^{\alpha-1}w(s)\,ds ,
\qquad t\in[c,d].
\]
For $\alpha\in(0,1)$ and $w\in C([c,d])$ the Caputo derivative is
${}^{C}\mathcal{D}^{\,\alpha}_{c^+}w:=\frac{d}{dt}\I{1-\alpha}{c}\bigl[w-w(c)\bigr]$
whenever the right-hand side exists; for absolutely continuous $w$ it equals
$\Gamma(1-\alpha)^{-1}\int_c^t(t-s)^{-\alpha}w'(s)\,ds$~\cite[Ch.~3]{Diethelm2010}.
For $\alpha=1$ we set ${}^{C}\mathcal{D}^{\,1}_{c^+}w=w'$.

\begin{lemma}[\cite{Diethelm2010,Kilbas2006}]\label{lem:inversion}
Let $\alpha\in(0,1]$, $\varphi\in C([c,d])$ and $w_c\in\mathbb{R}$. A function
$w\in C([c,d])$ satisfies ${}^{C}\mathcal{D}^{\,\alpha}_{c^+}w=\varphi$ on $(c,d]$
and $w(c)=w_c$ if and only if $w=w_c+\I{\alpha}{c}\varphi$ on $[c,d]$. Moreover
$\I{\alpha}{c}1(t)=(t-c)^{\alpha}/\Gamma(\alpha+1)$.
\end{lemma}

A \emph{partition} is a sequence $0=t_0<t_1<\cdots$, either finite with last
point $t_m=T$ or infinite with $t_k\to\infty$; we write $J_k=(t_{k-1},t_k]$,
$\Delta_k=t_k-t_{k-1}$ and $|\Pp|=\sup_k\Delta_k$. The order function
$p(\cdot)$ takes the value $p_k\in(0,1]$ on $J_k$.

\begin{definition}[Caputo derivative with memory reset]\label{def:vcd}
For $w$ continuous on $\bigcup_k\overline{J_k}$, put
$\Dr w(t):={}^{C}\mathcal{D}^{\,p_k}_{t_{k-1}^+}w(t)$ for $t\in J_k$.
\end{definition}

The operator has the semigroup property on each piece but not across the
nodes; on $J_k$ it is a constant-order Caputo derivative with lower terminal
$t_{k-1}$, so Lemma~\ref{lem:inversion} applies there exactly and no left-inverse
property of a variable-order integral, unavailable in
general~\cite{Ortigueira2019}, is needed.

For $\alpha,\beta>0$ let $E_{\alpha,\beta}(z)=\sum_{n\ge0}z^n/\Gamma(\alpha n+\beta)$
and $E_\alpha=E_{\alpha,1}$. We use the following facts, valid for
$\alpha\in(0,1]$, $b>0$ and $x\ge0$.
\begin{enumerate}
\item[(F1)] $E_\alpha$ is increasing on $[0,\infty)$, $E_\alpha(0)=1$, and
$0<E_\alpha(-x)\le1$, with equality only at $x=0$, and $E_\alpha(-x)$ is
decreasing in $x$, since it is completely monotone and not constant~\cite{Pollard1948}.
\item[(F2)] $0\le E_{\alpha,\alpha}(-x)\le1/\Gamma(\alpha)$, since
$E_{\alpha,\alpha}(-x)$ is completely monotone~\cite{Schneider1996}, hence
nonincreasing; and $E_{\alpha,\alpha}(x)\ge1/\Gamma(\alpha)$.
\item[(F3)] $\int_0^t s^{\alpha-1}E_{\alpha,\alpha}(-bs^\alpha)\,ds
=\bigl(1-E_\alpha(-bt^\alpha)\bigr)/b$, by termwise differentiation.
\item[(F4)] For $a\in\mathbb{R}$, $v_c\in\mathbb{R}$ and bounded measurable
$h$ on $[c,d]$, the unique continuous solution of
$v=v_c+\I{\alpha}{c}(av+h)$ is
$v(t)=v_cE_\alpha\bigl(a(t-c)^\alpha\bigr)+\int_c^t(t-s)^{\alpha-1}
E_{\alpha,\alpha}\bigl(a(t-s)^\alpha\bigr)h(s)\,ds$~\cite[Sect.~4.1]{Kilbas2006}.
\end{enumerate}

\begin{lemma}[Ye, Gao and Ding~\cite{YeGaoDing2007}]\label{lem:classic}
Let $\beta>0$, $b\ge0$, let $a\ge0$ be nondecreasing on $[c,d]$, and let $w\ge0$
be continuous with $w(t)\le a(t)+b\int_c^t(t-s)^{\beta-1}w(s)\,ds$ on $[c,d]$.
Then $w(t)\le a(t)E_\beta\bigl(b\Gamma(\beta)(t-c)^\beta\bigr)$.
\end{lemma}

\subsection{The problem}
Throughout, $f$ is continuous on $[0,T]\times\mathbb{R}$ (or
$[0,\infty)\times\mathbb{R}$) and there are $\ell_k\ge0$ with
\begin{equation}\label{eq:lip}
|f(t,x)-f(t,y)|\le\ell_k|x-y|,\qquad t\in\overline{J_k},\ x,y\in\mathbb{R}.
\end{equation}
A \emph{solution} of \eqref{eq:ivp} is a continuous $u$ that satisfies
\eqref{eq:ivp} on every $J_k$ in the sense of Definition~\ref{def:vcd}. We write
\begin{equation}\label{eq:Phi}
\varphi_k:=\frac{\Delta_k^{\,p_k}}{\Gamma(p_k+1)},\qquad
\Phi_K:=\sum_{k=1}^{K}\varphi_k,\qquad
\Phi(\Pp):=\sum_{k\ge1}\varphi_k .
\end{equation}

\begin{lemma}\label{lem:wp}
For every partition and every choice of orders, \eqref{eq:ivp} has a unique
solution. It is characterised by
\begin{equation}\label{eq:intform}
u(t)=u(t_{k-1})+\I{p_k}{t_{k-1}}f(\cdot,u)(t),\qquad t\in J_k,\ k\ge1 .
\end{equation}
\end{lemma}

\begin{proof}
By Lemma~\ref{lem:inversion}, $u$ solves \eqref{eq:ivp} on $J_k$ with the
datum $u(t_{k-1})$ if and only if \eqref{eq:intform} holds there. By
\eqref{eq:lip} the right-hand side of \eqref{eq:intform} is a contraction on
$C(\overline{J_k})$ in the norm $\sup_{J_k}|w(t)|e^{-\varpi(t-t_{k-1})}$ for
$\varpi$ large~\cite{Bielecki1956}, so the solution on $\overline{J_k}$ exists
and is unique; induction over $k$ gives the claim.
\end{proof}

\begin{definition}\label{def:approx}
Let $\varepsilon>0$. A continuous function $\tilde u$ is an
\emph{$\varepsilon$-approximate solution} of \eqref{eq:ivp} if
$|\tilde u(0)-u_0|\le\varepsilon$ and there is a measurable $\omega$ with
$|\omega|\le\varepsilon$ such that
$\tilde u(t)=\tilde u(t_{k-1})+\I{p_k}{t_{k-1}}\bigl[f(\cdot,\tilde u)+\omega\bigr](t)$
for $t\in J_k$ and every $k$. Problem \eqref{eq:ivp} is \emph{Ulam--Hyers stable}
on $[0,T]$ (or $[0,\infty)$) if there is $C$ such that every
$\varepsilon$-approximate solution satisfies $|\tilde u-u|\le C\varepsilon$
there.
\end{definition}

By Lemma~\ref{lem:inversion}, when $\omega$ is continuous this says
$|\Dr\tilde u-f(t,\tilde u)|\le\varepsilon$, the usual defining inequality.

\section{Refinement}\label{sec:refine}

\subsection{Two junction conventions}
We first compare the two ways of joining the pieces on the simplest data, where
both integrate in closed form. Let $q:[0,T]\to[q_-,q_+]\subset(0,1)$ be
Lipschitz with constant $L_q$, let $\Pp_n$ be the uniform partition into $n$
pieces of length $\Delta=T/n\le1$, let $q_k=q(t_{k-1})$ be the values of the
left-endpoint interpolant $q_n$ of $q$, and put
\[
\Gamma^{\flat}:=\min_{r\in[q_-,q_+]}\Gamma(r+1),\qquad
\psi(t,a):=\frac{t^{a}}{\Gamma(a+1)},\qquad u_\infty(t):=u_0+\psi\bigl(t,q(t)\bigr).
\]
In the first construction the lower limit is held at the origin: for each $k$,
$v_k$ solves ${}^{C}\mathcal{D}^{\,q_k}_{0^+}v_k=1$ on $[0,T]$ with $v_k(0)=u_0$,
and the approximation is the diagonal selection $u_n(t):=v_k(t)$ for $t\in J_k$,
the Caputo analogue of the construction of~\cite{Telli2026InfinitePartition}.
Each $v_k$ carries the history generated by its own order, so $u_n$ jumps at
the nodes. In the second, $w_n$ solves the reset problem
${}^{C}\mathcal{D}^{\,q_n(\cdot)}w_n=1$, $w_n(0)=u_0$, and is continuous.

\begin{proposition}\label{prop:formulations}
\begin{enumerate}
\item[(i)] \emph{(Lower limit at the origin.)} One has $u_n=u_0+\psi(\cdot,q_n(\cdot))$
and
\begin{equation}\label{eq:regular}
\begin{gathered}
\sup_{t\in[0,T]}|u_n(t)-u_\infty(t)|\le K_0L_q|\Pp_n|,\\
K_0:=\frac{1}{\Gamma^{\flat}}\Bigl[\max\Bigl\{\frac{1}{e\,q_-},\,T^{q_+}\ln^+T\Bigr\}
+\gamma_E\max\{1,T^{q_+}\}\Bigr],
\end{gathered}
\end{equation}
$\gamma_E$ being Euler's constant; the jumps of $u_n$ obey the same bound.
\item[(ii)] \emph{(Memory reset.)} One has
\begin{equation}\label{eq:singular}
w_n(T)-u_0=\sum_{k=1}^{n}\frac{\Delta^{\,q_k}}{\Gamma(q_k+1)},\qquad
T^{q_+}n^{\,1-q_+}\le w_n(T)-u_0\le\frac{T^{q_-}}{\Gamma^{\flat}}\,n^{\,1-q_-},
\end{equation}
so $w_n(T)\to\infty$ and the family $(w_n)$ has no limit.
\end{enumerate}
\end{proposition}

\begin{proof}
(i) By Lemma~\ref{lem:inversion}, $v_k=u_0+\psi(\cdot,q_k)$. By the mean value
theorem in $a$, $|u_n(t)-u_\infty(t)|\le L_q|\Pp_n|\sup_a|\partial_a\psi(t,a)|$,
where $\partial_a\psi(t,a)=t^a(\ln t-\Psi(a+1))/\Gamma(a+1)$ and $\Psi$ is the
digamma function. On $(0,1]$, $t^a|\ln t|\le1/(ea)\le1/(eq_-)$; on $[1,T]$ it is
at most $T^{q_+}\ln^+T$; $|\Psi|\le\gamma_E$ on $[1,2]$; $t^a\le\max\{1,T^{q_+}\}$;
and $\Gamma(a+1)\ge\Gamma^\flat$. The jump $\psi(t_k,q_{k+1})-\psi(t_k,q_k)$ is
estimated in the same way.
(ii) On $J_k$, $w_n(t)=w_n(t_{k-1})+(t-t_{k-1})^{q_k}/\Gamma(q_k+1)$ by
Lemma~\ref{lem:inversion}; telescoping gives the identity. Since $\Delta\le1$,
$\Delta^{q_+}\le\Delta^{q_k}\le\Delta^{q_-}$, and
$\Gamma^\flat\le\Gamma(q_k+1)\le1$; summing $n$ terms with $\Delta=T/n$ gives
\eqref{eq:singular}.
\end{proof}

\begin{remark}\label{rem:froz}
The limit $u_\infty$ in~(i) is the pointwise frozen-order expression; it is not
the solution of the problem obtained by applying a variable-order Caputo
operator to $q$ itself,
$\Gamma(1-q(t))^{-1}\int_0^t(t-s)^{-q(t)}u'(s)\,ds=1$, $u(0)=u_0$, and the two
differ by a quantity that does not vanish under refinement
(Section~\ref{sec:numerics}). The first-order rate in~(i) is therefore a
property of the scheme, and by~(ii) it does not carry over to the reset
convention.
\end{remark}

\subsection{The memoryless limit}
The divergence in Proposition~\ref{prop:formulations}(ii) has a simple cause:
each reset contributes a fresh increment $\Delta^{q}/\Gamma(q+1)$, which is much
larger than $\Delta$. Removing this factor identifies the refinement limit of
the reset convention for general data. Let $f:[0,T]\times\mathbb{R}\to\mathbb{R}$
be continuous with
\begin{equation}\label{eq:fLip}
|f(t,x)-f(s,y)|\le L_t|t-s|+L|x-y|,\qquad F_0:=\max_{t\in[0,T]}|f(t,0)|,
\end{equation}
and consider, for a finite partition $\Pp$ of $[0,T]$ and orders $p_k\in(0,1]$,
\begin{equation}\label{eq:scaled}
\Dr w=c_{\Pp}(t)\,f(t,w),\qquad w(0)=u_0,\qquad
c_{\Pp}(t):=\Gamma(p_k+1)\,\Delta_k^{\,1-p_k}\quad(t\in J_k).
\end{equation}
By Lemma~\ref{lem:wp}, $w(t_k)=w(t_{k-1})+\int_{J_k}\omega_k(s)f(s,w(s))\,ds$ with
$\omega_k(s)=p_k\Delta_k^{\,1-p_k}(t_k-s)^{p_k-1}$ and $\int_{J_k}\omega_k=\Delta_k$,
so the normalisation turns each reset step into a weighted Euler step of length
$\Delta_k$.

\begin{theorem}[Memoryless limit]\label{thm:memoryless}
Let $y$ solve $y'=f(t,y)$, $y(0)=u_0$, on $[0,T]$, and let $\Pp$ be a partition
with $L|\Pp|\le\frac12$. For every choice of orders $p_k\in(0,1]$ the solution
$w_{\Pp}$ of \eqref{eq:scaled} satisfies
\begin{equation}\label{eq:memoryless}
\sup_{t\in[0,T]}|w_{\Pp}(t)-y(t)|\le K_1|\Pp|,\qquad
K_1:=2M+\tfrac32(L_t+LM)\,T\,e^{LT},
\end{equation}
where $M:=F_0+LR$ and $R:=(|u_0|+F_0T)e^{2LT}$. In particular the refinement
limit exists, is the same for every choice of orders, and carries no memory.
\end{theorem}

\begin{proof}
\emph{A priori bound.} Since
$c_k\I{p_k}{t_{k-1}}1(t)=\Delta_k^{\,1-p_k}(t-t_{k-1})^{p_k}\le\Delta_k$ on $J_k$, the
quantity $m_k:=\sup_{J_k}|w|$ satisfies $m_k\le|w(t_{k-1})|+\Delta_k(F_0+Lm_k)$;
as $L\Delta_k\le\frac12$, $m_k\le(1+2L\Delta_k)(|w(t_{k-1})|+\Delta_kF_0)$, and by
induction $|w|\le(|u_0|+F_0t_k)e^{2Lt_k}\le R$ on $[0,t_k]$. Also
$|y|\le(|u_0|+F_0T)e^{LT}\le R$. Hence $|f(t,w(t))|,|f(t,y(t))|\le M$, and for
$s\in J_k$
\begin{equation}\label{eq:intrapiece}
|w(s)-w(t_{k-1})|\le M\Delta_k,\qquad|y(s)-y(t_{k-1})|\le M(s-t_{k-1}).
\end{equation}
\emph{Node recursion.} Let $e_k=w(t_k)-y(t_k)$, and write $w_k,y_k$ for the
nodal values. Since $\int_{J_k}\omega_k=\Delta_k$,
\begin{multline*}
e_k-e_{k-1}=\int_{J_k}\omega_k\bigl[f(s,w(s))-f(t_{k-1},w_{k-1})\bigr]ds
+\Delta_k\bigl[f(t_{k-1},w_{k-1})-f(t_{k-1},y_{k-1})\bigr]\\
+\int_{J_k}\bigl[f(t_{k-1},y_{k-1})-f(s,y(s))\bigr]ds .
\end{multline*}
By \eqref{eq:fLip} and \eqref{eq:intrapiece} the three terms are at most
$(L_t+LM)\Delta_k^2$, $L\Delta_k|e_{k-1}|$ and $\frac12(L_t+LM)\Delta_k^2$. Hence
$|e_k|\le(1+L\Delta_k)|e_{k-1}|+\frac32(L_t+LM)\Delta_k^2$ with $e_0=0$, and
$|e_k|\le\frac32(L_t+LM)e^{LT}\sum_j\Delta_j^2\le\frac32(L_t+LM)Te^{LT}|\Pp|$.
Finally, for $t\in J_k$,
$|w(t)-y(t)|\le|w(t)-w_{k-1}|+|e_{k-1}|+|y_{k-1}-y(t)|\le2M|\Pp|+|e_{k-1}|$.
\end{proof}

\begin{corollary}[The unnormalised problem]\label{cor:unscaled}
Let $p_k\in[p_-,p_+]\subset(0,1)$ and $|\Pp|<1$. Then
$\Phi(\Pp)\ge T|\Pp|^{\,p_+-1}$. If $f\ge\delta>0$, the solution $w_{\Pp}$ of
$\Dr w=f(t,w)$, $w(0)=u_0$, satisfies
$w_{\Pp}(T)-u_0\ge\delta\,\Phi(\Pp)\ge\delta\,T|\Pp|^{\,p_+-1}\to\infty$ as
$|\Pp|\to0$.
\end{corollary}

\begin{proof}
Since $\Delta_k<1$ and $\Gamma(p_k+1)\le1$,
$\Delta_k^{\,p_k}/\Gamma(p_k+1)\ge\Delta_k^{\,p_+}\ge\Delta_k|\Pp|^{\,p_+-1}$; sum over
$k$. By \eqref{eq:intform}, $w(t_k)-w(t_{k-1})=\I{p_k}{t_{k-1}}f(\cdot,w)(t_k)\ge
\delta\Delta_k^{\,p_k}/\Gamma(p_k+1)$; sum again.
\end{proof}

Without the normalisation the dynamics are thus accelerated on $J_k$ by the
factor $\Delta_k^{\,p_k-1}/\Gamma(p_k+1)$, which tends to infinity: positive forcing diverges, and
dissipative forcing collapses onto its equilibrium (Section~\ref{sec:numerics}).
The meaningful limits of the reset convention are those in which the orders vary
with the partition fixed, and the memoryless limit of
Theorem~\ref{thm:memoryless}.

\section{The product propagator}\label{sec:product}

The next inequality is the analytical core of the paper. Its bound is a
product of Mittag-Leffler factors, one per piece.

\begin{lemma}[Product inequality]\label{lem:gronwall}
Let $\ell_1,\ell_2,\dots\ge0$, $r_k\in(0,1]$ and $\sigma_0,\sigma_1,\dots\ge0$, and
let $w\ge0$ be continuous on $[0,t_K]$ with, for every $k\le K$ and $t\in J_k$,
\begin{equation}\label{eq:pieceineq}
w(t)\le\sigma_0+\sum_{j=1}^{k}\sigma_j+\sum_{j=1}^{k-1}\ell_j\,\I{r_j}{t_{j-1}}w(t_j)
+\ell_k\,\I{r_k}{t_{k-1}}w(t).
\end{equation}
Put $\kappa_k=E_{r_k}(\ell_k\Delta_k^{\,r_k})$, $A_1=\sigma_0+\sigma_1$ and
$A_{k+1}=\kappa_kA_k+\sigma_{k+1}$. Then
\begin{equation}\label{eq:piecebound}
w(t)\le A_k\,E_{r_k}\bigl(\ell_k(t-t_{k-1})^{r_k}\bigr),\qquad t\in J_k,\ k\le K,
\end{equation}
and consequently
\begin{equation}\label{eq:productbound}
\sup_{[0,t_K]}w\le A_K\kappa_K=\sigma_0\prod_{k=1}^{K}\kappa_k+\sum_{j=1}^{K}\sigma_j\prod_{k=j}^{K}\kappa_k .
\end{equation}
In particular $\sup_{[0,t_K]}w\le\sigma_0\prod_{k=1}^{K}\kappa_k$ when $\sigma_j=0$
for $j\ge1$.
\end{lemma}

\begin{proof}
For $t\in J_k$ put $S_k^\ast:=\sigma_0+\sum_{j<k}\bigl(\sigma_j+\ell_j\I{r_j}{t_{j-1}}w(t_j)\bigr)$,
which is constant on $J_k$; by \eqref{eq:pieceineq},
$w\le S_k^\ast+\sigma_k+\ell_k\I{r_k}{t_{k-1}}w$ there. Lemma~\ref{lem:classic}
with $a\equiv S_k^\ast+\sigma_k$, $\beta=r_k$ and $b=\ell_k/\Gamma(r_k)$ gives
\begin{equation}\label{eq:perpiece}
w(t)\le\bigl(S_k^\ast+\sigma_k\bigr)E_{r_k}\bigl(\ell_k(t-t_{k-1})^{r_k}\bigr),\qquad t\in J_k .
\end{equation}
Termwise integration of the series, with
$\I{r}{c}(\cdot-c)^{nr}=\Gamma(nr+1)(t-c)^{nr+r}/\Gamma(nr+r+1)$, gives
\begin{equation}\label{eq:mlidentity}
\ell\,\I{r}{c}\bigl[E_r(\ell(\cdot-c)^r)\bigr](t)=E_r\bigl(\ell(t-c)^r\bigr)-1 .
\end{equation}
Since $\I{r_k}{t_{k-1}}$ is monotone, inserting \eqref{eq:perpiece} and using
\eqref{eq:mlidentity} at $t=t_k$ gives
$S_{k+1}^\ast=S_k^\ast+\sigma_k+\ell_k\I{r_k}{t_{k-1}}w(t_k)\le(S_k^\ast+\sigma_k)\kappa_k$,
hence $S_{k+1}^\ast+\sigma_{k+1}\le\kappa_k(S_k^\ast+\sigma_k)+\sigma_{k+1}$. As
$S_1^\ast+\sigma_1=A_1$, induction gives $S_k^\ast+\sigma_k\le A_k$, and
\eqref{eq:perpiece} gives \eqref{eq:piecebound}. By (F1) the right-hand side of
\eqref{eq:piecebound} is at most $A_k\kappa_k$ on $J_k$, and $A_k\kappa_k$ is
nondecreasing in $k$ because $\kappa_k\ge1$ and $\sigma_{k+1}\ge0$; unrolling the
recursion gives the closed form in \eqref{eq:productbound}.
\end{proof}

\begin{remark}\label{rem:kappa-sharp}
No factor can be improved. For $\sigma_j=0$ ($j\ge1$) the extremal function,
the solution of \eqref{eq:pieceineq} with equality, is
$w=S_k^\ast E_{r_k}(\ell_k(\cdot-t_{k-1})^{r_k})$ on $J_k$, for which
\eqref{eq:mlidentity} gives $S_{k+1}^\ast=S_k^\ast\kappa_k$ \emph{exactly}; the
only inequality in the proof is the insertion of \eqref{eq:perpiece} under the
integral. No smallness condition on $\ell_k\Delta_k^{\,r_k}$ is involved.
\end{remark}

\begin{theorem}[Stability on every partition]\label{thm:stab}
Assume \eqref{eq:lip}, let $u$ be the solution of \eqref{eq:ivp} and
$\kappa_k=E_{p_k}(\ell_k\Delta_k^{\,p_k})$. Every $\varepsilon$-approximate solution
satisfies
\begin{equation}\label{eq:stab}
\sup_{[0,t_K]}|\tilde u-u|\le\varepsilon\Bigl(\prod_{k=1}^{K}\kappa_k
+\sum_{j=1}^{K}\varphi_j\prod_{k=j}^{K}\kappa_k\Bigr)
\le\varepsilon\,(1+\Phi_K)\prod_{k=1}^{K}\kappa_k
\qquad\text{for every }K .
\end{equation}
In particular \eqref{eq:ivp} is Ulam--Hyers stable on $[0,T]$ for every finite
partition, with constant $(1+\Phi(\Pp))\prod_k\kappa_k$.
\end{theorem}

\begin{proof}
Let $e=\tilde u-u$ and fix $K$. Iterating Definition~\ref{def:approx} and
\eqref{eq:intform} over the pieces, for $t\in J_k$, $k\le K$,
\[
e(t)=e(0)+\sum_{j<k}\I{p_j}{t_{j-1}}\bigl[f(\cdot,\tilde u)-f(\cdot,u)+\omega\bigr](t_j)
+\I{p_k}{t_{k-1}}\bigl[f(\cdot,\tilde u)-f(\cdot,u)+\omega\bigr](t).
\]
By \eqref{eq:lip}, $|\omega|\le\varepsilon$ and Lemma~\ref{lem:inversion}, $|e|$
satisfies \eqref{eq:pieceineq} with $r_k=p_k$, $\sigma_0=\varepsilon$ and
$\sigma_j=\varepsilon\varphi_j$, because
$\I{p_j}{t_{j-1}}\varepsilon(t)\le\varepsilon\varphi_j$ for $t\le t_j$.
Lemma~\ref{lem:gronwall} gives the first inequality in \eqref{eq:stab}, and
$\prod_{k=j}^{K}\kappa_k\le\prod_{k=1}^{K}\kappa_k$ the second.
\end{proof}

For linear equations the product is not an estimate but the propagator itself.

\begin{proposition}[Exact propagation]\label{prop:exact}
Let $a\in\mathbb{R}$ and let $u$ solve $\Dr u=au$, $u(0)=u_0$, on a finite or
infinite partition. Then $u(t)=u(t_{k-1})E_{p_k}(a(t-t_{k-1})^{p_k})$ on $J_k$ and
\begin{equation}\label{eq:exactprod}
u(t_K)=u_0\prod_{k=1}^{K}E_{p_k}\bigl(a\Delta_k^{\,p_k}\bigr),\qquad K\ge1 .
\end{equation}
\begin{enumerate}
\item[(i)] For $a\ge0$ the bound of Lemma~\ref{lem:gronwall} with $\ell_k=a$,
$r_k=p_k$, $\sigma_0=|u_0|$ and $\sigma_j=0$ ($j\ge1$) holds with equality at
every node.
\item[(ii)] If the schedule is periodic, $(\Delta_{k+m},p_{k+m})=(\Delta_k,p_k)$,
with period $\tau=\sum_{k=1}^m\Delta_k$, then for $u_0\neq0$
\[
\lim_{t\to\infty}\frac{\ln|u(t)|}{t}=\lambda(a):=\frac1\tau\sum_{k=1}^{m}\ln E_{p_k}\bigl(a\Delta_k^{\,p_k}\bigr).
\]
\end{enumerate}
\end{proposition}

\begin{proof}
On $J_k$ the first formula is (F4) with $h=0$; evaluating at $t_k$ and
iterating gives \eqref{eq:exactprod}. For $a\ge0$, $|u|$ satisfies
\eqref{eq:pieceineq} with equality, the extremal case of
Remark~\ref{rem:kappa-sharp}. For~(ii), $E_{p}(as^{p})>0$ for all real $a$ by
(F1), and for $t$ in the $(N+1)$-st period $u(t)$ equals
$u_0e^{N\tau\lambda(a)}$ times at most $m$ factors $E_{p_k}(as^{p_k})$,
$s\in[0,\Delta_k]$, which lie between positive constants independent of $N$.
\end{proof}

For a single constant order without reset, $E_p(at^p)$ grows like
$p^{-1}\exp(a^{1/p}t)$ for $a>0$ and decays like
$t^{-p}/(|a|\Gamma(1-p))$ for $a<0$. With reset, both regimes are governed by
the schedule through $\lambda(a)$, which is negative for every $a<0$ by
(F1): the decay becomes exponential (Section~\ref{sec:decay}).

\begin{remark}\label{rem:systems}
Lemma~\ref{lem:gronwall} is stated for arbitrary rates and orders so that it
applies verbatim to systems. For a vector problem whose components carry orders
$p_k^{(i)}$ on $J_k$ and pieces of length at most $1$, the kernels are dominated
by the kernel of order $r_k=\min_ip_k^{(i)}$ up to the factor
$\Gamma(r_k)/\min_i\Gamma(p_k^{(i)})$, and the sum of the componentwise errors
satisfies \eqref{eq:pieceineq} with correspondingly enlarged rates. We restrict
the presentation to scalar equations, where every bound below is attained.
\end{remark}

\section{Growth on the half-line}\label{sec:halfline}

Let the partition be infinite. The bound of Theorem~\ref{thm:stab} then
involves infinitely many factors, and the first question is whether their
product converges.

\begin{theorem}[Convergence criterion]\label{thm:dichotomy}
Let $\ell_k>0$, $r_k\in[p_-,p_+]\subset(0,1)$ and
$\kappa_k=E_{r_k}(\ell_k\Delta_k^{\,r_k})$. Then
\[
\prod_{k\ge1}\kappa_k<\infty\quad\Longleftrightarrow\quad\sum_{k\ge1}\ell_k\Delta_k^{\,r_k}<\infty .
\]
\end{theorem}

\begin{proof}
Since $\kappa_k\ge1$, the product converges if and only if
$\sum_k\ln\kappa_k<\infty$. If $\sum_k(\kappa_k-1)<\infty$, then
$\ln\kappa_k\le\kappa_k-1$ gives convergence. Conversely,
$\sum_k\ln\kappa_k<\infty$ forces $\kappa_k\to1$, hence $\kappa_k\le2$
eventually, and $\ln\kappa_k\ge(\kappa_k-1)/\kappa_k\ge(\kappa_k-1)/2$. Thus the
product converges if and only if $\sum_k(\kappa_k-1)<\infty$. For $r\in(0,1)$ and
$z\ge0$,
\begin{equation}\label{eq:crude}
\frac{z}{\Gamma(r+1)}\le E_r(z)-1\le\frac{zE_r(z)}{\Gamma(r+1)} ,
\end{equation}
the left inequality by retaining the term $n=1$ of the series, the right one
because $\Gamma(r+1)^n\le\Gamma(nr+1)$, which follows by induction from
$\Gamma(1+x)\Gamma(1+y)\le\Gamma(1+x+y)$ for $x,y\ge0$. With
$z_k=\ell_k\Delta_k^{\,r_k}$ and $\Gamma(r+1)\le1$, the left half gives
$\kappa_k-1\ge z_k$. If $\sum_kz_k<\infty$, then $Z:=\sup_kz_k<\infty$ and the
right half gives $\kappa_k-1\le z_kC_Z/\min_{r\in[p_-,p_+]}\Gamma(r+1)$ with
$C_Z:=\max_{r\in[p_-,p_+]}E_r(Z)$.
\end{proof}

\begin{corollary}[Structural obstruction]\label{cor:nogo}
If $\inf_k\ell_k>0$, then $\prod_{k\ge1}\kappa_k=\infty$ for every partition
with $t_k\to\infty$, whatever the dwell times.
\end{corollary}

\begin{proof}
Let $\ell_0=\inf_k\ell_k$ and suppose $\sum_k\ell_k\Delta_k^{\,r_k}<\infty$. Then
$\Delta_k\to0$, so $\Delta_k\le1$ and $\Delta_k^{\,r_k}\ge\Delta_k$ for $k\ge k_0$,
and $\sum_{k\ge k_0}\Delta_k\le\ell_0^{-1}\sum_k\ell_k\Delta_k^{\,r_k}<\infty$
contradicts $t_k\to\infty$.
\end{proof}

A system that keeps switching therefore cannot be given a constant majorant by
iterating the per-piece estimate. The next theorem shows that the resulting
growth is genuine. We assume
\begin{equation}\label{eq:H}
\sup_k\ell_k\le\bar\ell,\qquad0<\Delta_-\le\Delta_k\le\Delta_+<\infty,\qquad
p_k\in[p_-,p_+]\subset(0,1)\qquad(k\ge1),
\end{equation}
and put
\[
\Delta^\sharp:=\max\{\Delta_+^{\,p_-},\Delta_+^{\,p_+}\},\quad
\Gamma^\flat:=\min_{r\in[p_-,p_+]}\Gamma(r+1),\quad
\varphi^\sharp:=\frac{\Delta^\sharp}{\Gamma^\flat},
\]
$\kappa^\sharp:=\max_{r\in[p_-,p_+]}E_r(\bar\ell\Delta^\sharp)$,
$\lambda^\sharp:=\ln\kappa^\sharp/\Delta_-$ and
$\delta_-:=\min\{\Delta_-^{\,p_-},\Delta_-^{\,p_+}\}$. For $t>0$ let $K(t)$ be the
index with $t\in J_{K(t)}$, and $K(0)=1$; since $t>t_{K(t)-1}\ge(K(t)-1)\Delta_-$,
$K(t)<1+t/\Delta_-$.

\begin{theorem}[Growth regime]\label{thm:halfline}
Assume \eqref{eq:lip} and \eqref{eq:H}.
\begin{enumerate}
\item[(i)] Every $\varepsilon$-approximate solution satisfies, for $t\ge0$,
\begin{equation}\label{eq:growthbound}
|\tilde u(t)-u(t)|\le\varepsilon\bigl(1+\Phi_{K(t)}\bigr)\prod_{k\le K(t)}\kappa_k
\le\varepsilon\Bigl(1+\varphi^\sharp\bigl(1+\tfrac{t}{\Delta_-}\bigr)\Bigr)\kappa^\sharp e^{\lambda^\sharp t}.
\end{equation}
\item[(ii)] If moreover $\ell_k\ge\ell_0>0$ for every $k$, the factor
$1+\Phi_{K(t)}$ can be replaced by a constant: for $t\ge0$,
\begin{equation}\label{eq:growthsharp}
|\tilde u(t)-u(t)|\le\varepsilon\,C_\ast\prod_{k\le K(t)}\kappa_k
\le\varepsilon\,C_\ast\kappa^\sharp e^{\lambda^\sharp t},\qquad
C_\ast:=1+\varphi^\sharp\,\frac{1+\ell_0\delta_-}{\ell_0\delta_-} .
\end{equation}
\item[(iii)] Let $f(t,x)=ax$ with $a\ge0$ and $u_0=0$, so that $u\equiv0$, and let
$\tilde u$ solve $\Dr\tilde u=a\tilde u+\varepsilon$, $\tilde u(0)=0$. Then
$\tilde u$ is an $\varepsilon$-approximate solution and
\begin{equation}\label{eq:lowerbound}
\tilde u(t_K)\ge\varepsilon\,\delta_-\max\Bigl\{K,\ \prod_{k=2}^{K}E_{p_k}\bigl(a\Delta_k^{\,p_k}\bigr)\Bigr\},
\qquad K\ge1 .
\end{equation}
In particular \eqref{eq:ivp} is not Ulam--Hyers stable on $[0,\infty)$, and for
a periodic schedule $t^{-1}\ln\tilde u(t)\to\lambda(a)$, the exponent of
Proposition~\ref{prop:exact}.
\end{enumerate}
\end{theorem}

\begin{proof}
(i) The first inequality is \eqref{eq:stab} with $K=K(t)$. Since
$\Delta_k^{\,p_k}\le\Delta^\sharp$ (consider $\Delta_+<1$ and $\Delta_+\ge1$
separately), each term of $\Phi_K$ is at most $\varphi^\sharp$, and by (F1)
and continuity of $E_r(z)$ in $r$, $\kappa_k\le\kappa^\sharp$. Hence the middle
term is at most $\varepsilon(1+\varphi^\sharp K(t))(\kappa^\sharp)^{K(t)}$, and
$K(t)<1+t/\Delta_-$ gives the second inequality.
(ii) Retaining the term $n=1$ of the series and using $\Gamma(p_k+1)\le1$ and
$\Delta_k^{\,p_k}\ge\delta_-$ gives $\kappa_k\ge1+\ell_0\delta_-=:\kappa_\ast>1$.
In the first bound of \eqref{eq:stab} with $K=K(t)$,
\[
\sum_{j=1}^{K}\varphi_j\prod_{k=j}^{K}\kappa_k
=\prod_{k=1}^{K}\kappa_k\sum_{j=1}^{K}\frac{\varphi_j}{\prod_{k<j}\kappa_k}
\le\prod_{k=1}^{K}\kappa_k\,\varphi^\sharp\sum_{j\ge1}\kappa_\ast^{-(j-1)}
=\prod_{k=1}^{K}\kappa_k\,\varphi^\sharp\,\frac{\kappa_\ast}{\kappa_\ast-1},
\]
which is the first inequality in \eqref{eq:growthsharp}; the second follows as
in~(i).
(iii) On $J_k$, (F4) with $h\equiv\varepsilon$ gives
$\tilde u(t)=\tilde u(t_{k-1})E_{p_k}(as^{p_k})+\varepsilon\int_0^s\sigma^{p_k-1}
E_{p_k,p_k}(a\sigma^{p_k})\,d\sigma$, $s=t-t_{k-1}$. By induction $\tilde u\ge0$,
and by (F2) the integral is at least $s^{p_k}/\Gamma(p_k+1)$. At $s=\Delta_k$,
since $\Gamma(p_k+1)\le1$,
$\tilde u(t_k)\ge\kappa_k\tilde u(t_{k-1})+\varepsilon\delta_-$ with
$\kappa_k=E_{p_k}(a\Delta_k^{\,p_k})\ge1$, whence
$\tilde u(t_K)\ge\varepsilon\delta_-\sum_{j=1}^{K}\prod_{k=j+1}^{K}\kappa_k$. Every
summand is at least $\varepsilon\delta_-$, and the summand $j=1$ is
$\varepsilon\delta_-\prod_{k=2}^K\kappa_k$; this is \eqref{eq:lowerbound}. For a
periodic schedule, \eqref{eq:lowerbound}, part~(i) and
Proposition~\ref{prop:exact}(ii) bound $\ln\tilde u(t_K)$ above and below by
$t_K\lambda(a)+O(\ln t_K)$, and the values inside the pieces are handled as in
Proposition~\ref{prop:exact}.
\end{proof}

\begin{remark}\label{rem:halfline}
For $f(t,x)=ax$ with $a>0$, parts~(ii) and~(iii) (with $\ell_0=a$) show that
$\tilde u(t_K)/(\varepsilon\prod_{k\le K}\kappa_k)$ stays between
$\delta_-/\kappa_1$ and $C_\ast$: the product is attained up to a constant
factor, and no method can give a better exponential rate. For $a=0$ the factor
$1+\Phi_{K(t)}$ in~(i) cannot be removed, since then $\kappa_k=1$ and
$\tilde u(t_K)\ge K\varepsilon\delta_-$; it is needed exactly when the Lipschitz
constants may degenerate. Parts~(i) and~(ii) are
exponential-type Ulam stability estimates in the sense
of~\cite{WangLi2014,GaoYuWang2015}, obtained for bounded, not necessarily
integrable, Lipschitz data. On a compact interval such an estimate is
Ulam--Hyers stability (Theorem~\ref{thm:stab}); on the half-line the two
notions separate, and part~(iii) shows that the separation occurs as soon as the
linear part is non-negative. The separation itself is not caused by the reset:
for one constant order, $\varepsilon t^p/\Gamma(p+1)$ is an
$\varepsilon$-approximate solution of ${}^{C}\mathcal{D}^{\,p}_{0^+}u=0$, $u(0)=0$.
What the reset changes is that the rate is set by the schedule.
\end{remark}

\section{Decay: the dissipative regime}\label{sec:decay}

For a single constant order the decay of ${}^{C}\mathcal{D}^{\,p}_{0^+}u=-bu$ is
algebraic, $u_0E_p(-bt^p)\sim u_0t^{-p}/(b\Gamma(1-p))$, and no exponential
decay is possible, and frozen-order variable-order Caputo systems decay
algebraically as well~\cite{Khalid2026FOML}; this is why stability of fractional systems is measured in
the Mittag-Leffler sense~\cite{LiChenPodlubny2009}. The reset changes this.
Consider, on an infinite partition,
\begin{equation}\label{eq:dissipative}
\Dr u=-bu+g(t,u),\qquad t>0,\qquad u(0)=u_0,
\end{equation}
with $b>0$, $g$ continuous and $|g(t,x)-g(t,y)|\le L|x-y|$, where $L<b$. Put
\[
c:=b-L>0,\qquad \hat E_k(t):=E_{p_k}\bigl(-c(t-t_{k-1})^{p_k}\bigr),\qquad
\hat\theta_k:=\hat E_k(t_k)=E_{p_k}\bigl(-c\Delta_k^{\,p_k}\bigr),
\]
and $\hat\theta:=\sup_k\hat\theta_k$; by (F1) and continuity in $p$,
$\hat\theta<1$ whenever $p_k\in[p_-,p_+]\subset(0,1]$ and $\inf_k\Delta_k>0$.

\begin{theorem}[Exponential decay and Ulam--Hyers stability]\label{thm:dissipative}
Assume $L<b$.
\begin{enumerate}
\item[(i)] Any two solutions of \eqref{eq:dissipative} satisfy, for $t\in J_k$,
\begin{equation}\label{eq:dissip-decay}
|u(t)-\bar u(t)|\le|u_0-\bar u_0|\,\hat E_k(t)\prod_{j<k}\hat\theta_j .
\end{equation}
Consequently, if $\hat\theta<1$ and $\Delta_+:=\sup_k\Delta_k<\infty$, then
$|u(t)-\bar u(t)|\le\hat\theta^{-1}e^{-\hat\gamma t}|u_0-\bar u_0|$ with
$\hat\gamma:=-\ln\hat\theta/\Delta_+>0$, and for a periodic schedule
$\limsup_{t\to\infty}t^{-1}\ln|u(t)-\bar u(t)|\le\lambda(-c)<0$, the exponent of
Proposition~\ref{prop:exact}. For $g(t,x)=Lx$, \eqref{eq:dissip-decay} is an
equality.
\item[(ii)] For every partition, every $\varepsilon$-approximate solution
satisfies
\[
\sup_{t\ge0}|\tilde u(t)-u(t)|\le C_{UH}\,\varepsilon,\qquad
C_{UH}:=\max\Bigl\{1,\frac{1}{b-L}\Bigr\},
\]
and the constant cannot be improved.
\end{enumerate}
\end{theorem}

\begin{proof}
Let $e=\tilde u-u$ (in~(i), $e=\bar u-u$ and $\varepsilon=0$) and $e_k=e(t_k)$. On
$J_k$, $e=e_{k-1}+\I{p_k}{t_{k-1}}(-be+h)$ with
$h=g(\cdot,\tilde u)-g(\cdot,u)+\omega$ bounded and measurable, and
$|h|\le L|e|+\varepsilon$. By (F4),
\[
e(t)=e_{k-1}E_k(t)+\int_{t_{k-1}}^{t}K_k(t-s)\,h(s)\,ds,
\]
where $E_k(t):=E_{p_k}\bigl(-b(t-t_{k-1})^{p_k}\bigr)$ and
$K_k(r):=r^{p_k-1}E_{p_k,p_k}(-br^{p_k})$,
and $E_k\ge0$, $0\le K_k(r)\le r^{p_k-1}/\Gamma(p_k)$ by (F1) and (F2). Hence
$w:=|e|$ satisfies $w\le\mathcal{T}_kw$ on $\overline{J_k}$, where
\[
\mathcal{T}_kv(t):=|e_{k-1}|E_k(t)+\int_{t_{k-1}}^{t}K_k(t-s)\bigl(Lv(s)+\varepsilon\bigr)ds .
\]
The operator $\mathcal{T}_k$ is monotone, and by the bound on $K_k$ it is a
contraction on $C(\overline{J_k})$ in a Bielecki norm~\cite{Bielecki1956}; let
$v_k$ be its fixed point. Iterating $w\le\mathcal{T}_kw$ gives
$w\le\mathcal{T}_k^nw\to v_k$, so $|e|\le v_k$ on $J_k$. With $h:=Lv_k+\varepsilon$
fixed, the fixed-point identity says that $v_k$ is the function of (F4) with
$a=-b$; by the uniqueness in (F4), $v_k=|e_{k-1}|+\I{p_k}{t_{k-1}}(-cv_k+\varepsilon)$.
Applying (F4) again, now with $a=-c$ and $h\equiv\varepsilon$, together with (F3),
\begin{equation}\label{eq:dissip-piece}
|e(t)|\le v_k(t)=|e_{k-1}|\,\hat E_k(t)+\frac{\varepsilon}{c}\bigl(1-\hat E_k(t)\bigr),
\qquad t\in J_k .
\end{equation}
(i) With $\varepsilon=0$, \eqref{eq:dissip-piece} gives $|e_k|\le\hat\theta_k|e_{k-1}|$
and, by induction, \eqref{eq:dissip-decay}. Since $\hat E_k\le1$ and
$t\le t_k\le k\Delta_+$, $\prod_{j<k}\hat\theta_j\le\hat\theta^{k-1}\le
\hat\theta^{-1}e^{-\hat\gamma t}$. For a periodic schedule the product over $N$
periods equals $e^{N\tau\lambda(-c)}$, and the remaining factors are at most $1$.
For $g(t,x)=Lx$ the equation is $\Dr u=-cu$, and Proposition~\ref{prop:exact}
turns \eqref{eq:dissip-decay} into an equality.
(ii) By (F1), $\hat E_k(t)\in(0,1]$, so \eqref{eq:dissip-piece} bounds $|e(t)|$
by a convex combination of $|e_{k-1}|$ and $\varepsilon/c$; by induction
$|e(t)|\le\max\{|e_0|,\varepsilon/c\}\le C_{UH}\varepsilon$ for all $t\ge0$. For the
optimality let $g(t,x)=Lx$ and $u_0=0$, so $u\equiv0$. The solution
with $\tilde u(0)=\varepsilon$ and $\omega=0$ has $|e(0)|=\varepsilon$, so the
constant $1$ is needed; and the solution of $\Dr\tilde u=-c\tilde u+\varepsilon$, $\tilde u(0)=0$,
which is an $\varepsilon$-approximate solution, satisfies
\eqref{eq:dissip-piece} with equality, so that
$\tilde u(t_k)=\hat\theta_k\tilde u(t_{k-1})+(1-\hat\theta_k)\varepsilon/c\to\varepsilon/c$
whenever $\hat\theta<1$.
\end{proof}

Part~(i) is the effect specific to the reset: each completed piece contracts by
the factor $\hat\theta_k<1$, so the algebraic tail of the Mittag-Leffler
function never forms. The comparison function $v_k$ solves the linear reset
equation with coefficient $-(b-L)$, so the threshold $L<b$ and the rate
$\lambda(-c)$ are those of the linearisation, and both are attained for
$g(t,x)=Lx$. Part~(ii) requires no condition on the dwell times. It is the
counterpart of Theorem~\ref{thm:halfline}(iii): Ulam--Hyers stability on the
half-line holds when the linear part is dissipative, and fails for linear
equations with non-negative coefficient. For a single constant order,
Ulam--Hyers stability of \eqref{eq:dissipative} follows from the integrability of
$t^{p-1}E_{p,p}(-bt^p)$; what the reset adds is the exponential rate in~(i).

\section{Numerical illustrations}\label{sec:numerics}

Linear problems are integrated exactly piece by piece with (F4); nonlinear
ones with the product-rectangle rule restarted at every node. Near each node the
solution behaves like $(t-t_{k-1})^{p_k}$, the initial layer of Caputo
problems~\cite{Stynes2017Graded} recurring at every reset; all orders below are
at least $0.6$, and the error levels reported below are unchanged when the step
is halved.

\begin{figure}[ht]
\centering
\includegraphics[width=\linewidth]{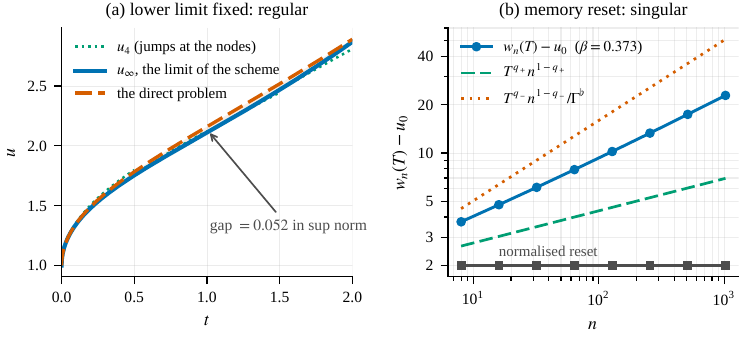}
\caption{The two junction conventions on the same data,
$q(t)=0.5+0.15t$ on $[0,2]$, $u_0=1$. Left: with the lower limit at the origin
the diagonal selection $u_n$ ($n=4$, jumps at the nodes) converges to
$u_\infty$; the shaded gap to the direct variable-order problem does not close
(Remark~\ref{rem:froz}). Right: with the memory reset, $w_n(T)-u_0$ grows
without bound between the two bounds of \eqref{eq:singular}; with the forcing
normalised as in Theorem~\ref{thm:memoryless} it equals $T$ for every $n$
(squares), the value of the memoryless limit.}
\label{fig:dichotomy}
\end{figure}

\smallskip\noindent\emph{Refinement.} For $q(t)=0.5+0.15t$ on $[0,2]$ and
$u_0=1$, the error of the first convention in
Proposition~\ref{prop:formulations}(i) halves at each refinement, from
$3.848\times10^{-3}$ at $n=64$ to $2.396\times10^{-4}$ at $n=1024$, and
\eqref{eq:regular} with $K_0=2.495783$ holds at every $n$ with a factor of about
$3.05$ to spare. Under the reset the measured growth exponent of $w_n(T)-u_0$
over $n=8$ to $1024$ is $0.3731$, inside the interval $[0.20,0.50]$ predicted by
\eqref{eq:singular}. Product integration of the direct variable-order problem of
Remark~\ref{rem:froz} on $4000$ points differs from $u_\infty$ by
$5.22\times10^{-2}$ in the supremum norm (Figure~\ref{fig:dichotomy}).

For Theorem~\ref{thm:memoryless} take $f(t,y)=1-y$, $u_0=0$, $T=2$, so that
$y=1-e^{-t}$. With orders $p_k=0.6+0.3\sin(7t_{k-1})$ the supremum error
decreases from $2.156\times10^{-2}$ at $n=16$ to $3.615\times10^{-4}$ at
$n=1024$, the observed rates rising from $0.949$ to $0.998$; with orders drawn at
random from $[0.3,0.9]$, independently for every partition, it decreases from
$2.943\times10^{-2}$ to $7.772\times10^{-4}$. In all runs $n\,\mathrm{err}/T$
stays below $0.3979$. Without the normalisation and with $p\equiv0.6$, the value
at $t=1$ is $0.908792$, $0.986951$, $0.999542$ and $0.999999$ for $n=16$, $64$,
$256$ and $1024$, against $y(1)=0.632121$: the collapse onto the equilibrium
predicted after Corollary~\ref{cor:unscaled}.

\smallskip\noindent\emph{Growth.} For the alternating schedule
$(\Delta_k,p_k)=(\tfrac12,0.6),(1,0.8)$, Proposition~\ref{prop:exact} gives
$\lambda(1)=1.377800$ and $\lambda(-1)=-1.052548$; without reset the equation of
order $p$ grows at the rate $1$ for $a=1$ and decays only algebraically for
$a=-1$. For the approximate solution of Theorem~\ref{thm:halfline}(iii) with
$a=1$ and $\varepsilon=10^{-3}$, the ratio of $\tilde u(t_K)$ to the lower bound
$\varepsilon\delta_-\prod_{k=2}^K\kappa_k$ is $4.1743$ for $K=20$, $40$ and $80$,
and the observed growth rate over $[30,60]$ is $1.377800=\lambda(1)$, whereas
the coarse exponent of \eqref{eq:growthbound} is $\lambda^\sharp=2.893196$. The
constant of \eqref{eq:growthsharp} is $C_\ast=4.067772$, and the ratio of
$\tilde u(t_K)$ to $\varepsilon C_\ast\prod_{k\le K}\kappa_k$ settles at $0.2458$,
so the sharp bound of Theorem~\ref{thm:halfline}(ii) is attained up to a factor
of about four; the ratio to the bound of~(i), which carries $1+\Phi_{K(t)}$,
falls to $0.0136$ at $K=80$.

\begin{figure}[ht]
\centering
\includegraphics[width=\linewidth]{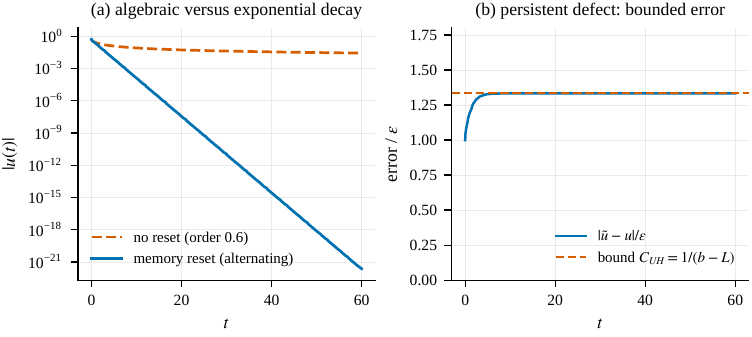}
\caption{The dissipative regime of Theorem~\ref{thm:dissipative}, alternating
schedule $(\Delta_k,p_k)=(\tfrac12,0.6),(1,0.8)$. Left:
$\Dr u=-u+\tfrac14\sin u$, $u_0=\tfrac12$; with memory reset the decay is
exponential, without reset (order $0.6$ throughout) it is algebraic. Right: an
$\varepsilon$-approximate solution with a persistent defect $\varepsilon=10^{-3}$;
the error rises to the bound $C_{UH}\varepsilon=\varepsilon/(b-L)$ and stays below
it.}
\label{fig:regimes}
\end{figure}

\smallskip\noindent\emph{Decay.} For $\Dr u=-u$ with order $0.6$, the solution
without reset is $E_{0.6}(-t^{0.6})$, equal to $1.201\times10^{-1}$,
$7.838\times10^{-2}$ and $5.107\times10^{-2}$ at $t=10$, $20$ and $40$; resetting
every unit of time gives $E_{0.6}(-1)^t$, equal to $1.455\times10^{-4}$,
$2.118\times10^{-8}$ and $4.485\times10^{-16}$, the exact rate being $0.883515$.
For $b=1$, $g(t,u)=\frac14\sin u$ on the alternating schedule,
Theorem~\ref{thm:dissipative} with $c=b-L=\frac34$ gives $\hat\theta=0.612244$, the
uniform rate $\hat\gamma=0.490624$, the periodic rate $-\lambda(-c)=0.817304$ and
$C_{UH}=1.333333$. The computed solution with $u_0=\frac12$ decays at the rate
$0.817939$, just above the guaranteed $0.817304$, with
$|u(60)|=2.410\times10^{-22}$ against $2.672\times10^{-2}$ without reset. With a
persistent defect $\varepsilon=10^{-3}$ and initial residual $\varepsilon$, the
error rises to $1.333333\,\varepsilon$ from below, the value $C_{UH}\varepsilon$
of Theorem~\ref{thm:dissipative}(ii): near the equilibrium the effective
Lipschitz constant of $\frac14\sin u$ is $L$ itself, and the bound is attained
in the limit (Figure~\ref{fig:regimes}).

\section{Concluding remarks}

Freezing a variable order on a partition forces a choice of how the pieces are
joined, and the reset convention gives that choice a definite analytic content.
Refinement destroys memory: after normalisation the limit is the ordinary
differential equation $y'=f(t,y)$, and without it there is no limit. The
solution operator is a chain governed by the product of per-piece
Mittag-Leffler factors, which is exact for linear equations; on the half-line
it diverges for every schedule with non-decaying data, the resulting
exponential growth of perturbations is attained up to a constant factor, and
Ulam--Hyers stability fails for linear equations with non-negative coefficient.
When the linear part is dissipative the same multiplicative structure contracts:
up to the linearisation threshold $\mathrm{Lip}(g)<b$, the decay is exponential
at the rate of the linearised reset equation, and Ulam--Hyers stability holds on
the half-line for every schedule with the sharp constant $\max\{1,1/(b-L)\}$.

Several questions remain. For
systems with memory terms that are not reset, such as Volterra terms with lower
limit at the origin, the chain structure is only partial, and the analogues of
Theorems~\ref{thm:memoryless} and~\ref{thm:dissipative} are open. Orders in
$(1,2)$, where two initial values are transmitted across each node, and
tempered kernels~\cite{Hristova2024Tempered} are natural extensions.


\backmatter

\bmhead{Supplementary information}
The Python programs that reproduce every number and figure of this article are
available as ancillary files with this arXiv submission.

\bibliography{ejm-references}


\begin{thebibliography}{26}
\ifx \bisbn   \undefined \def \bisbn  #1{ISBN #1}\fi
\ifx \binits  \undefined \def \binits#1{#1}\fi
\ifx \bauthor  \undefined \def \bauthor#1{#1}\fi
\ifx \batitle  \undefined \def \batitle#1{#1}\fi
\ifx \bjtitle  \undefined \def \bjtitle#1{#1}\fi
\ifx \bvolume  \undefined \def \bvolume#1{\textbf{#1}}\fi
\ifx \byear  \undefined \def \byear#1{#1}\fi
\ifx \bissue  \undefined \def \bissue#1{#1}\fi
\ifx \bfpage  \undefined \def \bfpage#1{#1}\fi
\ifx \blpage  \undefined \def \blpage #1{#1}\fi
\ifx \burl  \undefined \def \burl#1{\textsf{#1}}\fi
\ifx \doiurl  \undefined \def \doiurl#1{\url{https://doi.org/#1}}\fi
\ifx \betal  \undefined \def \betal{\textit{et al.}}\fi
\ifx \binstitute  \undefined \def \binstitute#1{#1}\fi
\ifx \binstitutionaled  \undefined \def \binstitutionaled#1{#1}\fi
\ifx \bctitle  \undefined \def \bctitle#1{#1}\fi
\ifx \beditor  \undefined \def \beditor#1{#1}\fi
\ifx \bpublisher  \undefined \def \bpublisher#1{#1}\fi
\ifx \bbtitle  \undefined \def \bbtitle#1{#1}\fi
\ifx \bedition  \undefined \def \bedition#1{#1}\fi
\ifx \bseriesno  \undefined \def \bseriesno#1{#1}\fi
\ifx \blocation  \undefined \def \blocation#1{#1}\fi
\ifx \bsertitle  \undefined \def \bsertitle#1{#1}\fi
\ifx \bsnm \undefined \def \bsnm#1{#1}\fi
\ifx \bsuffix \undefined \def \bsuffix#1{#1}\fi
\ifx \bparticle \undefined \def \bparticle#1{#1}\fi
\ifx \barticle \undefined \def \barticle#1{#1}\fi
\bibcommenthead
\ifx \bconfdate \undefined \def \bconfdate #1{#1}\fi
\ifx \botherref \undefined \def \botherref #1{#1}\fi
\ifx \url \undefined \def \url#1{\textsf{#1}}\fi
\ifx \bchapter \undefined \def \bchapter#1{#1}\fi
\ifx \bbook \undefined \def \bbook#1{#1}\fi
\ifx \bcomment \undefined \def \bcomment#1{#1}\fi
\ifx \oauthor \undefined \def \oauthor#1{#1}\fi
\ifx \citeauthoryear \undefined \def \citeauthoryear#1{#1}\fi
\ifx \endbibitem  \undefined \def \endbibitem {}\fi
\ifx \bconflocation  \undefined \def \bconflocation#1{#1}\fi
\ifx \arxivurl  \undefined \def \arxivurl#1{\textsf{#1}}\fi
\csname PreBibitemsHook\endcsname

\bibitem[\protect\citeauthoryear{Samko and Ross}{1993}]{SamkoRoss1993}
\begin{barticle}
\bauthor{\bsnm{Samko}, \binits{S.G.}},
\bauthor{\bsnm{Ross}, \binits{B.}}:
\batitle{Integration and differentiation to a variable fractional order}.
\bjtitle{Integral Transforms Spec. Funct.}
\bvolume{1},
\bfpage{277}--\blpage{300}
(\byear{1993})
\doiurl{10.1080/10652469308819027}
\end{barticle}
\endbibitem

\bibitem[\protect\citeauthoryear{Samko}{1995}]{Samko1995}
\begin{barticle}
\bauthor{\bsnm{Samko}, \binits{S.G.}}:
\batitle{Fractional integration and differentiation of variable order}.
\bjtitle{Anal. Math.}
\bvolume{21},
\bfpage{213}--\blpage{236}
(\byear{1995})
\doiurl{10.1007/BF01911126}
\end{barticle}
\endbibitem

\bibitem[\protect\citeauthoryear{Lorenzo and
  Hartley}{2002}]{LorenzoHartley2002}
\begin{barticle}
\bauthor{\bsnm{Lorenzo}, \binits{C.F.}},
\bauthor{\bsnm{Hartley}, \binits{T.T.}}:
\batitle{Variable order and distributed order fractional operators}.
\bjtitle{Nonlinear Dyn.}
\bvolume{29},
\bfpage{57}--\blpage{98}
(\byear{2002})
\doiurl{10.1023/A:1016586905654}
\end{barticle}
\endbibitem

\bibitem[\protect\citeauthoryear{Ortigueira et~al.}{2019}]{Ortigueira2019}
\begin{barticle}
\bauthor{\bsnm{Ortigueira}, \binits{M.D.}},
\bauthor{\bsnm{Val\'erio}, \binits{D.}},
\bauthor{\bsnm{Machado}, \binits{J.T.}}:
\batitle{Variable order fractional systems}.
\bjtitle{Commun. Nonlinear Sci. Numer. Simul.}
\bvolume{71},
\bfpage{231}--\blpage{243}
(\byear{2019})
\doiurl{10.1016/j.cnsns.2018.12.003}
\end{barticle}
\endbibitem

\bibitem[\protect\citeauthoryear{Garrappa et~al.}{2021}]{Garrappa2021}
\begin{barticle}
\bauthor{\bsnm{Garrappa}, \binits{R.}},
\bauthor{\bsnm{Giusti}, \binits{A.}},
\bauthor{\bsnm{Mainardi}, \binits{F.}}:
\batitle{Variable-order fractional calculus: a change of perspective}.
\bjtitle{Commun. Nonlinear Sci. Numer. Simul.}
\bvolume{102},
\bfpage{105904}
(\byear{2021})
\doiurl{10.1016/j.cnsns.2021.105904}
\end{barticle}
\endbibitem

\bibitem[\protect\citeauthoryear{Khalid and
  Taha}{2026}]{KhalidTaha2026Lyapunov}
\begin{barticle}
\bauthor{\bsnm{Khalid}, \binits{T.A.}},
\bauthor{\bsnm{Taha}, \binits{N.E.}}:
\batitle{Quadratic {L}yapunov estimates for variable-order fractional
  derivatives: kernel monotonicity and definition-dependence}.
\bjtitle{Mathematics}
\bvolume{14},
\bfpage{3486}
(\byear{2026})
\doiurl{10.3390/math14193486}
\end{barticle}
\endbibitem

\bibitem[\protect\citeauthoryear{Umarov and
  Steinberg}{2009}]{UmarovSteinberg2009}
\begin{barticle}
\bauthor{\bsnm{Umarov}, \binits{S.}},
\bauthor{\bsnm{Steinberg}, \binits{S.}}:
\batitle{Variable order differential equations with piecewise constant
  order-function and diffusion with changing modes}.
\bjtitle{Z. Anal. Anwend.}
\bvolume{28},
\bfpage{431}--\blpage{450}
(\byear{2009})
\doiurl{10.4171/ZAA/1392}
\end{barticle}
\endbibitem

\bibitem[\protect\citeauthoryear{Zhang}{2018}]{Zhang2018RACSAM}
\begin{barticle}
\bauthor{\bsnm{Zhang}, \binits{S.}}:
\batitle{The uniqueness result of solutions to initial value problems of
  differential equations of variable-order}.
\bjtitle{Rev. R. Acad. Cienc. Exactas F{\'\i}s. Nat. Ser. A Mat. RACSAM}
\bvolume{112},
\bfpage{407}--\blpage{423}
(\byear{2018})
\doiurl{10.1007/s13398-017-0389-4}
\end{barticle}
\endbibitem

\bibitem[\protect\citeauthoryear{Telli et~al.}{2023}]{TelliSouidStamova2023}
\begin{barticle}
\bauthor{\bsnm{Telli}, \binits{B.}},
\bauthor{\bsnm{Souid}, \binits{M.S.}},
\bauthor{\bsnm{Stamova}, \binits{I.}}:
\batitle{Boundary-value problem for nonlinear fractional differential equations
  of variable order with finite delay via {K}uratowski measure of
  noncompactness}.
\bjtitle{Axioms}
\bvolume{12},
\bfpage{80}
(\byear{2023})
\doiurl{10.3390/axioms12010080}
\end{barticle}
\endbibitem

\bibitem[\protect\citeauthoryear{O'Regan et~al.}{2024}]{Hristova2024Tempered}
\begin{barticle}
\bauthor{\bsnm{O'Regan}, \binits{D.}},
\bauthor{\bsnm{Hristova}, \binits{S.}},
\bauthor{\bsnm{Agarwal}, \binits{R.P.}}:
\batitle{Ulam-type stability results for variable order {$\Psi$}-tempered
  {C}aputo fractional differential equations}.
\bjtitle{Fractal Fract.}
\bvolume{8},
\bfpage{11}
(\byear{2024})
\doiurl{10.3390/fractalfract8010011}
\end{barticle}
\endbibitem

\bibitem[\protect\citeauthoryear{Telli
  et~al.}{2026}]{Telli2026InfinitePartition}
\begin{barticle}
\bauthor{\bsnm{Telli}, \binits{I.N.}},
\bauthor{\bsnm{Telli}, \binits{B.}},
\bauthor{\bsnm{Souid}, \binits{M.S.}},
\bauthor{\bsnm{Pinelas}, \binits{S.}}:
\batitle{Solvability and stability of nonlinear variable-order fractional
  boundary value problems via new infinite-partition}.
\bjtitle{AIMS Math.}
\bvolume{11},
\bfpage{22748}--\blpage{22769}
(\byear{2026})
\doiurl{10.3934/math.2026918}
\end{barticle}
\endbibitem

\bibitem[\protect\citeauthoryear{Khalid et~al.}{2026}]{Khalid2026psi}
\begin{barticle}
\bauthor{\bsnm{Khalid}, \binits{T.A.}},
\bauthor{\bsnm{Taha}, \binits{N.E.}},
\bauthor{\bsnm{Zubair}, \binits{S.A.M.}},
\bauthor{\bsnm{Elamin}, \binits{M.}},
\bauthor{\bsnm{Tajer}, \binits{K.W.N.}}:
\batitle{A frozen-order fractional integral equation associated with
  {$\psi$}-{C}aputo variable-order boundary value problems: uniform {G}reen
  function estimates, convergence rates and the residual in the differential
  equation}.
\bjtitle{Axioms}
\bvolume{15},
\bfpage{894}
(\byear{2026})
\doiurl{10.3390/axioms15120894}
\end{barticle}
\endbibitem

\bibitem[\protect\citeauthoryear{Wang and Li}{2014}]{WangLi2014}
\begin{barticle}
\bauthor{\bsnm{Wang}, \binits{J.}},
\bauthor{\bsnm{Li}, \binits{X.}}:
\batitle{{$E_{\alpha}$}-{U}lam type stability of fractional order ordinary
  differential equations}.
\bjtitle{J. Appl. Math. Comput.}
\bvolume{45},
\bfpage{449}--\blpage{459}
(\byear{2014})
\doiurl{10.1007/s12190-013-0731-8}
\end{barticle}
\endbibitem

\bibitem[\protect\citeauthoryear{Gao et~al.}{2015}]{GaoYuWang2015}
\begin{barticle}
\bauthor{\bsnm{Gao}, \binits{Z.}},
\bauthor{\bsnm{Yu}, \binits{X.}},
\bauthor{\bsnm{Wang}, \binits{J.}}:
\batitle{Exp-type {U}lam--{H}yers stability of fractional differential
  equations with positive constant coefficient}.
\bjtitle{Adv. Differ. Equ.}
\bvolume{2015},
\bfpage{238}
(\byear{2015})
\doiurl{10.1186/s13662-015-0578-4}
\end{barticle}
\endbibitem

\bibitem[\protect\citeauthoryear{Li et~al.}{2009}]{LiChenPodlubny2009}
\begin{barticle}
\bauthor{\bsnm{Li}, \binits{Y.}},
\bauthor{\bsnm{Chen}, \binits{Y.}},
\bauthor{\bsnm{Podlubny}, \binits{I.}}:
\batitle{{M}ittag-{L}effler stability of fractional order nonlinear dynamic
  systems}.
\bjtitle{Automatica}
\bvolume{45},
\bfpage{1965}--\blpage{1969}
(\byear{2009})
\doiurl{10.1016/j.automatica.2009.04.003}
\end{barticle}
\endbibitem

\bibitem[\protect\citeauthoryear{Mu et~al.}{2026}]{MuLiLong2026}
\begin{barticle}
\bauthor{\bsnm{Mu}, \binits{Q.}},
\bauthor{\bsnm{Li}, \binits{B.}},
\bauthor{\bsnm{Long}, \binits{F.}}:
\batitle{Stability analysis for a class of novel variable-order {C}aputo
  fractional-order dual switching system}.
\bjtitle{Fractal Fract.}
\bvolume{10},
\bfpage{461}
(\byear{2026})
\doiurl{10.3390/fractalfract10070461}
\end{barticle}
\endbibitem

\bibitem[\protect\citeauthoryear{Khalid et~al.}{2026}]{Khalid2026FOML}
\begin{barticle}
\bauthor{\bsnm{Khalid}, \binits{T.A.}},
\bauthor{\bsnm{Taha}, \binits{N.E.}},
\bauthor{\bsnm{Zubair}, \binits{S.A.M.}},
\bauthor{\bsnm{Ahmed}, \binits{H.M.E.}},
\bauthor{\bsnm{Mahmoud}, \binits{B.A.A.}}:
\batitle{Frozen-order {M}ittag-{L}effler functions, algebraic decay and
  well-posedness for variable-order {C}aputo systems}.
\bjtitle{Fractal Fract.}
\bvolume{10},
\bfpage{887}
(\byear{2026})
\doiurl{10.3390/fractalfract10120887}
\end{barticle}
\endbibitem

\bibitem[\protect\citeauthoryear{Fe\v{c}kan et~al.}{2012}]{Feckan2012Concept}
\begin{barticle}
\bauthor{\bsnm{Fe\v{c}kan}, \binits{M.}},
\bauthor{\bsnm{Zhou}, \binits{Y.}},
\bauthor{\bsnm{Wang}, \binits{J.}}:
\batitle{On the concept and existence of solution for impulsive fractional
  differential equations}.
\bjtitle{Commun. Nonlinear Sci. Numer. Simul.}
\bvolume{17},
\bfpage{3050}--\blpage{3060}
(\byear{2012})
\doiurl{10.1016/j.cnsns.2011.11.017}
\end{barticle}
\endbibitem

\bibitem[\protect\citeauthoryear{Agarwal
  et~al.}{2017}]{AgarwalHristovaORegan2017}
\begin{barticle}
\bauthor{\bsnm{Agarwal}, \binits{R.}},
\bauthor{\bsnm{Hristova}, \binits{S.}},
\bauthor{\bsnm{O'Regan}, \binits{D.}}:
\batitle{Non-instantaneous impulses in {C}aputo fractional differential
  equations}.
\bjtitle{Fract. Calc. Appl. Anal.}
\bvolume{20},
\bfpage{595}--\blpage{622}
(\byear{2017})
\doiurl{10.1515/fca-2017-0032}
\end{barticle}
\endbibitem

\bibitem[\protect\citeauthoryear{Diethelm}{2010}]{Diethelm2010}
\begin{bbook}
\bauthor{\bsnm{Diethelm}, \binits{K.}}:
\bbtitle{The Analysis of Fractional Differential Equations}.
\bsertitle{Lecture Notes in Mathematics},
vol. \bseriesno{2004}.
\bpublisher{Springer},
\blocation{Berlin}
(\byear{2010}).
\doiurl{10.1007/978-3-642-14574-2}
\end{bbook}
\endbibitem

\bibitem[\protect\citeauthoryear{Kilbas et~al.}{2006}]{Kilbas2006}
\begin{bbook}
\bauthor{\bsnm{Kilbas}, \binits{A.A.}},
\bauthor{\bsnm{Srivastava}, \binits{H.M.}},
\bauthor{\bsnm{Trujillo}, \binits{J.J.}}:
\bbtitle{Theory and Applications of Fractional Differential Equations}.
\bsertitle{North-Holland Mathematics Studies},
vol. \bseriesno{204}.
\bpublisher{Elsevier},
\blocation{Amsterdam}
(\byear{2006})
\end{bbook}
\endbibitem

\bibitem[\protect\citeauthoryear{Pollard}{1948}]{Pollard1948}
\begin{barticle}
\bauthor{\bsnm{Pollard}, \binits{H.}}:
\batitle{The completely monotonic character of the {M}ittag-{L}effler function
  {$E_a(-x)$}}.
\bjtitle{Bull. Amer. Math. Soc.}
\bvolume{54},
\bfpage{1115}--\blpage{1116}
(\byear{1948})
\doiurl{10.1090/S0002-9904-1948-09132-7}
\end{barticle}
\endbibitem

\bibitem[\protect\citeauthoryear{Schneider}{1996}]{Schneider1996}
\begin{barticle}
\bauthor{\bsnm{Schneider}, \binits{W.R.}}:
\batitle{Completely monotone generalized {M}ittag-{L}effler functions}.
\bjtitle{Expo. Math.}
\bvolume{14},
\bfpage{3}--\blpage{16}
(\byear{1996})
\end{barticle}
\endbibitem

\bibitem[\protect\citeauthoryear{Ye et~al.}{2007}]{YeGaoDing2007}
\begin{barticle}
\bauthor{\bsnm{Ye}, \binits{H.}},
\bauthor{\bsnm{Gao}, \binits{J.}},
\bauthor{\bsnm{Ding}, \binits{Y.}}:
\batitle{A generalized {G}ronwall inequality and its application to a
  fractional differential equation}.
\bjtitle{J. Math. Anal. Appl.}
\bvolume{328},
\bfpage{1075}--\blpage{1081}
(\byear{2007})
\doiurl{10.1016/j.jmaa.2006.05.061}
\end{barticle}
\endbibitem

\bibitem[\protect\citeauthoryear{Bielecki}{1956}]{Bielecki1956}
\begin{barticle}
\bauthor{\bsnm{Bielecki}, \binits{A.}}:
\batitle{Une remarque sur la m{\'e}thode de {B}anach--{C}acciopoli--{T}ikhonov
  dans la th{\'e}orie des {\'e}quations diff{\'e}rentielles ordinaires}.
\bjtitle{Bull. Acad. Polon. Sci. Cl. III}
\bvolume{4},
\bfpage{261}--\blpage{264}
(\byear{1956})
\end{barticle}
\endbibitem

\bibitem[\protect\citeauthoryear{Stynes et~al.}{2017}]{Stynes2017Graded}
\begin{barticle}
\bauthor{\bsnm{Stynes}, \binits{M.}},
\bauthor{\bsnm{O'Riordan}, \binits{E.}},
\bauthor{\bsnm{Gracia}, \binits{J.L.}}:
\batitle{Error analysis of a finite difference method on graded meshes for a
  time-fractional diffusion equation}.
\bjtitle{SIAM J. Numer. Anal.}
\bvolume{55},
\bfpage{1057}--\blpage{1079}
(\byear{2017})
\doiurl{10.1137/16M1082329}
\end{barticle}
\endbibitem

\end{thebibliography}

\end{document}